\documentclass[11pt,reqno]{amsart}

\usepackage{xcolor} 
\usepackage{fancybox}
\usepackage{dashbox}
\usepackage{microtype}
\newboolean{showcomments}
\setboolean{showcomments}{true}
\ifthenelse{\boolean{showcomments}}
{ \newcommand{\mynote}[3]{
  \fbox{\bfseries\sffamily\scriptsize#1}
  {\small$\blacktriangleright$\textsf{\emph{\color{#3}{#2}}}$\blacktriangleleft$}}}
{ \newcommand{\mynote}[3]{}}

  \usepackage{float}

  \usepackage{pgffor}
  \usepackage{tikz}
  \usetikzlibrary{calc,3d,arrows,positioning,shapes.misc}

  \usepackage[english]{babel}
  \usepackage{amsthm}
  \usepackage{amsmath}
  \usepackage{amssymb}
  \usepackage[latin1]{inputenc}
  \usepackage{setspace}
  \usepackage{enumitem}
  \usepackage{stmaryrd}

  \usepackage[colorlinks=true,linkcolor=blue!45!black,citecolor=blue!45!black,urlcolor=blue!45!black]{hyperref}

  \usepackage{array}
  \usepackage{graphicx}
  \usepackage[babel]{csquotes}
  \usepackage{geometry}
  \usepackage{bbm}
  \usepackage[all]{xy}
  \usepackage{mathrsfs}

\usepackage{mathtools}

  \theoremstyle{plain}
  \newtheorem{theorem}{Theorem}
  \newtheorem*{theorem*}{Theorem}
  
  \newtheorem{corollary}{Corollary}
  
  \newtheorem{lemma}{Lemma}
  
  \theoremstyle{definition}
  \newtheorem{definition}{Definition}
  \newtheorem{example}{Example}
  \newtheorem{remark}{Remark}
  \newtheorem*{notation*}{Notation}

  \newcommand{\step}[1]{\par\medskip\par\noindent\textit{#1}} 
	\allowdisplaybreaks[3]

  \def \E{\mathcal{E}}

  \def \N{\mathbb{N}}
  \def \R{\mathbb{R}}
  \def \Z{\mathbb{Z}}

  \renewcommand {\div} {\operatorname{div}}
  \newcommand {\dist} {\operatorname{dist}}
  
  \newcommand {\eps} {\varepsilon}

  \newcommand {\uu} {u}
  \newcommand {\UU} {U}
  \newcommand {\vv} {v}
  \newcommand {\torus} {\mathbb{T}^d}

  \newcommand{\dd}{\mathrm{d}}

  \title[Quasiconvex gradient flows]{Gradient flows of quasiconvex energies:\\ Existence and weak--strong uniqueness}

\author{Tim Laux}
\address{Institute for Mathematics and Interdisciplinary Center for Scientific Computing\\
         Heidelberg University\\
         Im Neuenheimer Feld 205\\
         D-69120 Heidelberg\\
         Germany}
\email{tim.laux@math.uni-heidelberg.de}

    \date{\today}

\begin{document}

    \begin{abstract}
      We introduce a notion of weak solutions to gradient flows of quasiconvex energies, prove their global existence and weak--strong uniqueness.
      These new solutions are Young-measure valued and satisfy an energy dissipation relation in the spirit of De Giorgi.
      We show that they are generated by minimizing movements, the natural time-discretization of a gradient flow;
      and they satisfy a weak--strong uniqueness and stability principle.

      \medskip

  \medskip

\noindent \textbf{Mathematical Subject Classification (MSC2020)}: 
35A15 (primary); 
35K45; 
35D30; 
49J45; 
35A02 (secondary). 

  \end{abstract}

\maketitle


\section{Introduction}

We prove the global existence and weak--strong uniqueness of measure-valued solutions to the gradient flow
\begin{equation}\label{eq:GF}
  \partial_t \uu = \div DW (\nabla \uu )
\end{equation}
for strongly quasiconvex energy densities $W \colon \R^{n\times d}\to [0,\infty)$. 

\medskip

Quasiconvexity is the natural condition for variational problems. 
Originally introduced by Morrey~\cite{Morrey}, it is the sharp condition for the weak lower semi-continuity of the energy functional 
\[
  E[\uu]=\int W(\nabla \uu)\,\dd x
\] 
on vector-valued Sobolev spaces. 
Therefore, under mild coercivity conditions, minimizers exist in this class~\cite{Morrey}.
Evans~\cite{Evans_QC} proved a partial regularity theory for these minimizers provided that $W$ is strongly quasiconvex.
Most recently, De~Filippis, Kristensen, Mingione, and Strong~\cite{DeFilippisKristensenMingioneStrong} showed under the same conditions that the singular set of minimizers is small in the sense that its Hausdorff dimension is strictly smaller than the ambient dimension $d$.

\medskip

Much less is known for the associated $L^2$-gradient flow~\eqref{eq:GF}. 
Since strong quasiconvexity implies strong rank-1 convexity, $W$ satisfies a uniform Legendre--Hadamard condition and the system~\eqref{eq:GF} is strongly parabolic. 
Therefore, strong solutions to~\eqref{eq:GF} exist for short time. 
But a global-in-time existence theory of (weak) solutions has been a major open problem for a long time, see Evans' overview article~\cite[Section 1(c)(ii)]{evansMonotonicityFormulaeVariational2013}.
Particular classes were studied in~\cite{EvansSavinGangbo, TangZhang}.
For convex energies, the theory is well-developed, see the book of Ambrosio-Gigli-Savar\'e~\cite{AGS_book_GradientFlows} and the work of B\"ogelein et al.~\cite{Boegeleinetal_Integral-convexity} (see also~\cite{KimYan_integral-convexity}).
However, in the quasiconvex case, uniqueness and regularity fail catastrophically:
M\"uller, Rieger, and \v{S}ver\'ak~\cite{MuellerRiegerSverak_parabolic} constructed Lipschitz-continuous weak solutions of~\eqref{eq:GF} with a regular forcing that are nowhere $C^1$. 
With the same mechanism, they prove non-uniqueness of the forced equation.
Yan~\cite{Yan_Convex_integration2020} proved the non-uniqueness and instability of Lipschitz-continuous weak solutions of the unforced equation~\eqref{eq:GF} for certain strongly polyconvex energies; see also~\cite{Yan_nonuniqueness2024, GuoKimYan2026} for nowhere smooth weak solutions. 

\medskip

This shows that the PDE~\eqref{eq:GF} does not carry sufficient information and the underlying gradient-flow structure should be exploited in different ways. 
In the present paper, we introduce a notion of measure-valued solutions that is modeled after De~Giorgi's curves of maximal slope~\cite{DeGiorgi_New} for abstract gradient flows.  
These solutions are characterized by an optimal energy dissipation inequality and completely avoid the PDE~\eqref{eq:GF} itself.
More precisely, the new solutions come in the form of a triple $(\uu,\nu,e)$, where the map $\uu \colon \torus\times(0,T)\to \R^n$ is enhanced by a Young measure generated by spatial gradients, $\nu=(\nu_{x,t})_{x\in \torus, t\in (0,T)}$, and an energy function $e\colon (0,T)\to [0,\infty)$. 
Together, they satisfy a sharp energy-dissipation inequality in the spirit of De~Giorgi~\cite{DeGiorgi_New}. 
This solution concept allows for a soft existence proof, but it is sufficiently strong to capture the dynamics~\eqref{eq:GF}, as is shown by the weak--strong uniqueness principle.
Young-measure solutions of~\eqref{eq:GF}, also for non-quasiconvex $W$, obtained by implicit time discretization go back to Kinderlehrer and Pedregal~\cite{KinderlehrerPedregal} and Demoulini~\cite{Demoulini1996, Demoulini1997}; for gradient flows of non-convex functionals in Hilbert spaces see Rossi and Savar\'e~\cite{RossiSavare} and Mielke, Rossi, and Savar\'e~\cite{MielkeRossiSavare}.
The new feature of the present solution concept is that it comes with a weak--strong uniqueness principle.
We stress that our solutions are measure-valued, so that the global existence of weak solutions to~\eqref{eq:GF} that are solely given by functions remains open.

\medskip

In his regularity paper~\cite{Evans_QC}, Evans pointed out analogies between quasiconvex variational problems and minimal surfaces. 
We capitalize on this analogy by extending it to the related gradient flows: The notion of weak solutions here is the natural measure-valued De~Giorgi solution, just like the varifold De~Giorgi solutions of Hensel and the author~\cite{HenselLaux_DeGiorgi} in case of mean curvature flow (which itself had several predecessors, for which conditional existence results were known~\cite{lauxotto_de_giorgi,serfaty, FuchsLaux}).
In our context of quasiconvex energies, the natural measures are (gradient) Young measures, as they appear in relaxation of non-quasiconvex energies and in quasiconvex elastodynamics as shown by Koumatos and Spirito~\cite{Koumatos-Spiritou_quasiconvex-elastodynamics} (see also~\cite{Demoulini-Stuart-Tzavaras_polyconvex-elastodynamics} for the polyconvex case and~\cite{GalanopoulouVikelisKoumatos} for thermoelasticity).
Just like in the case of mean curvature flow~\cite{HenselLaux_DeGiorgi}, the weak solutions enjoy a general existence and weak--strong uniqueness theory. 
More precisely, we can even show that the standard time discretization (minimizing movements) can be used to construct solutions starting from any finite energy initial configuration, cf.~Theorem~\ref{thm:ex}.
Moreover, the weak--strong uniqueness comes with a stability estimate, Theorem~\ref{thm:ws}, as it follows from a relative entropy inequality.
Although the strategy is related, the proofs here are significantly easier than in the case of mean curvature flow. 
A key ingredient for the weak--strong uniqueness is the coercivity of the relative energy, which is a G{\aa}rding inequality (Lemma~\ref{lemma:garding}) like the one of Koumatos and Spirito~\cite{Koumatos-Spiritou_quasiconvex-elastodynamics} and of Koumatos and Vikelis~\cite{KoumatosVikelis}, who prove such an inequality for $p\geq2$ by a compactness argument; our proof is direct and also covers the superlinear subquadratic case $1<p<2$.
While we address existence and uniqueness questions for the gradient flow~\eqref{eq:GF} here, a partial regularity theory for these solutions remains open. 
This seems challenging as we do not have local estimates or a monotonicity formula (as in Brakke's mean curvature flow), but instead only the global energy-dissipation inequality.

\section{Setting and Main Results}
\subsection{Notation and setting}
We consider the flat $d$-dimensional torus $\torus$, and maps from $\torus$ (or $\torus \times (0,T)$) to $\R^n$ with $d,n \in \N$. 
For such a map $\uu=(u_i)_{1\leq i\leq n}$, we denote its gradient (or rather Jacobian matrix) by $\nabla \uu = (\partial_\alpha u_i)_{1\leq \alpha\leq d, 1\leq i\leq n}$.
We also fix an integrability exponent $1<p<\infty$. 
We write $(\cdot,\cdot)$ and $\lVert\cdot\rVert$ for the scalar product and induced norm on $L^2(\torus)$ for scalar-, vector-, and matrix-valued maps.
The $L^p$-norm is instead denoted by $\lVert\cdot\rVert_p$.
And we mostly work on the Sobolev space $W^{1,p}=W^{1,p}(\torus;\R^n)$ and the natural subspace
\[
  X_p := W^{1,p}(\torus;\R^n) \cap L^2(\torus;\R^n).
\]
Note that by the Sobolev embedding, $X_p=W^{1,p}$ for $p\geq \frac{2d}{d+2}$. In particular, this always holds if $p\geq2$ or $d\leq2$.
For vectors $a,b\in \R^n$ we write $a\cdot b = \sum_{i=1}^na_ib_i$ and $|a|=\sqrt{a\cdot a}$ for the Euclidean scalar product and induced norm.
Similarly, for matrices $A,B\in \R^{n\times d}$ we denote by $A:B = \sum_{i=1}^n\sum_{\alpha=1}^d A_{i,\alpha} B_{i,\alpha}$ the Euclidean inner product and by $|A| = \sqrt{A:A}$ the induced norm.
For a function $W\in C^2(\R^{n\times d})$ we denote the gradient by $DW(\xi) \in \R^{n\times d}$ and the Hessian by $D^2W(\xi) \colon \R^{n\times d} \to \R^{n\times d}$; note that we have the symmetry $A\colon D^2W(\xi)B = B\colon D^2W(\xi)A$ for all $A,B\in \R^{n\times d}$.
We abbreviate spatial integrals by $\int (\cdot)\, \dd x = \int_{\torus} (\cdot)\, \dd x$.

For a vector or matrix $\xi$ we define
\[
  V_p(\xi) := \big( 1+ |\xi|^2 \big)^{\frac{p-2}2}|\xi|^2.
\]
We collect some basic properties of this function, whose elementary proofs are omitted. 
\begin{lemma}\label{lemma:Vp}
  Let $1<p<\infty$ and $V_p$ be given as above.
  \begin{enumerate}[label=(\roman*), ref=(\roman*)]
    \item \label{item:Vp_almost triangle inequality}
    $V_p(\xi)$ is an increasing function of $|\xi|$, and for all $\xi$, $\xi'$ and all $s\geq1$, it holds
    \[
      V_p(s\xi) \leq s^{\max\{p,2\}} V_p(\xi), \quad V_p(\xi+\xi') \leq 2^{\max\{p,2\}} \big( V_p(\xi)+V_p(\xi')\big).
    \]
    \item \label{item:Vp_comparable}
    For all $\xi$ we have
    \begin{align*}
      \max\{ |\xi|^2,|\xi|^p\} 
      & \leq V_p(\xi) 
        \leq \max\{1,2^{\frac{p-4}2}\} \big( |\xi|^2+|\xi|^p\big)
      && \text{if $p\geq2$,}
      \\
      2^{\frac{p-2}2} \min\{ |\xi|^2,|\xi|^p\}  
      & \leq V_p(\xi)
        \leq \min\{|\xi|^2,|\xi|^p\}.
      &&\text{if $p<2$.}
    \end{align*}
    \item \label{item:Vp_Lip}
    There exists a constant $C=C(p)$ such that for all $\xi$, $\xi'$ 
    \[
      |V_p(\xi)-V_p(\xi')| \leq C \big( |\xi|+|\xi'|+|\xi|^{p-1} + |\xi'|^{p-1}\big) |\xi -\xi'|.
    \]
    \item \label{item:Vp_upgrade weak to strong}
     If $(z_k)_k$ is bounded in $L^p(\torus)$ and $\int V_p(z_k)\,\dd x \to 0$, then $z_k\to 0$ in $L^p(\torus)$.
  \end{enumerate}
\end{lemma}

We make the following assumptions on the energy density $W$.
\begin{enumerate}[label=(A\arabic*), ref=(A\arabic*)]
  \item
  \label{A:regularity} \emph{Regularity.} $W\in C^3(\R^{n\times d})$, $W\geq0$, and $|DW(\xi)| \leq C \big( 1+|\xi|^{p-1}\big)$ for all $\xi \in \R^{n\times d}$.
  \item
  \label{A:quasiconvexity} \emph{Strong quasiconvexity.} There exists a constant $\gamma >0$ such that for all $A \in \R^{n\times d}$ and all $\phi \in W^{1,p}(\torus;\R^n)$ it holds
  \begin{equation}
    \int \big( W(A+\nabla \phi)- W(A)\big)\,\dd x
    \geq 
    \begin{cases}
    \displaystyle
    \gamma \int \big(1+|\nabla \phi|^{p-2}\big)|\nabla\phi|^2\, \dd x& \text{if }p\geq 2,
    \\[2ex]
    \displaystyle
    \gamma \int \big(1+|A|^2+|\nabla \phi|^{2}\big)^{\frac{p-2}{2}}|\nabla\phi|^2\, \dd x& \text{if }p<2.
    \end{cases}
  \end{equation}
\end{enumerate}

\begin{remark}\label{remark:on_assumptions}
  Assumption~\ref{A:quasiconvexity} is the standard notion of strong quasiconvexity (cf.~\cite{Evans_QC} for $p\geq2$ and~\cite{CarozzaFuscoMingione} for $p<2$).
  In both cases~\ref{A:quasiconvexity} implies that $W$ is quasiconvex. Replacing~$\phi$ by~$\varepsilon\phi$ and letting~$\varepsilon\to0$ one obtains, analogous to the case of (weakly) quasiconvex functions~\cite{Dacorogna_book_DirectMethodsCalculus}, the strong Legendre--Hadamard condition 
  \[
    (a\otimes b) : D^2W(\xi)(a\otimes b) \geq \lambda(\xi) |a|^2 |b|^2 \quad\text{for all } \xi\in\R^{n\times d},\, a\in\R^n, \text{ and } b\in\R^d,
  \] 
  with $\lambda(\xi)=2\gamma$ if $p\ge2$ and $\lambda(\xi)=2\gamma(1+|\xi|^2)^{(p-2)/2}$ if $p<2$. 
  So~\eqref{eq:GF} is a parabolic system.
\end{remark}

  For $A, \xi \in \R^{n\times d}$ we define 
  \begin{equation}\label{eq:def g}
    g_A( \xi) := W( A+\xi) - W(A) - DW(A):\xi.
  \end{equation}
  To construct our relative entropy between a strong solution $\UU$ and a weak solution $\uu$, we wish to evaluate this at $A=\nabla \UU$ and $``\xi = \nabla \uu- \nabla \UU$'', where of course we need to integrate against the Young measure instead of plugging in $\nabla \uu$ itself in the nonlinear term.
  We record some basic properties of the energy, its density, and the expansion~\eqref{eq:def g}.
  
\begin{lemma}\label{lemma:relative entropy density}
  Assume~\ref{A:regularity} and~\ref{A:quasiconvexity}.
  
  \begin{enumerate}[label=(\roman*), ref=(\roman*)]
  \item \label{item:p growth and Lip for W}
  For all $\xi,\xi' \in \R^{n\times d}$ we have $0\leq W(\xi) \leq C\big( 1+ |\xi|^p\big)$ and 
  \[
    |W(\xi)-W(\xi')| \leq C_W \big(1 + |\xi|^{p-1} + |\xi'|^{p-1} \big) |\xi-\xi'|.
  \]
  \item \label{item:first variation}
  The functional $E$ is finite and strongly continuous on $W^{1,p}$, and for $\uu,\phi\in W^{1,p}$
  \[
    \frac{\dd}{\dd s} \Big|_{s=0} E[\uu+s\phi] 
    = \int DW(\nabla \uu): \nabla \phi\,\dd x.
  \]
  \item \label{item:W1p bound energy}
  $\lVert \nabla \uu \rVert_p^p \leq 1 + C_0 E[\uu]$ for all $\uu\in W^{1,p}$, with $C_0:=2^\frac{|p-2|}{2}/\gamma$.
  \item \label{item:weak lsc}
  If $\uu_k\rightharpoonup \uu$ in $W^{1,p}$, then $E[\uu] \leq \liminf_{k} E[\uu_k]$.
  \item \label{item:relative entropy density Taylor}
  For every $K<\infty$ there are a constant $L_K<\infty$ and a non-decreasing function $\vartheta_K\colon[0,\infty) \to [0,\infty)$ with $\vartheta_K(r) \to 0$ as $r\to0$ such that for all $A,A'\in \R^{n\times d}$ with $|A|,|A'|\leq K$ and all $\xi \in \R^{n\times d}$
  \begin{align}
    |g_A(\xi)| 
    &\leq
    L_K V_p(\xi),
    \\
    |DW(A+\xi) - DW(A) -D^2W(A)\xi|
    &\leq 
    L_K V_p(\xi),
    \\
    |g_A(\xi)-g_{A'}(\xi)|
    &\leq 
    \vartheta_K(|A-A'|)V_p(\xi).
  \end{align}
  \item \label{item:strong qc in terms of Vp}
  For every $K<\infty$, any $A\in \R^{n\times d}$ with $|A|\leq K$ and all $\phi \in W^{1,p}$
  \begin{equation}\label{eq:strong qc in terms of Vp}
    \int \big( 
      W(A+\nabla \phi) - W(A)  
    \big)\,\dd x
    \geq \gamma_K \int V_p(\nabla \phi)\, \dd x,
  \end{equation}
  where $\gamma_K:= \min\{1,2^{\frac{4-p}{2}}\}\gamma$ if $p\geq 2$ and $\gamma_K:=(1+K^2)^{\frac{p-2}2}\gamma$ if $p<2$.
  \end{enumerate}
\end{lemma}

\begin{proof}
\ref{item:p growth and Lip for W} follows from integrating~\ref{A:regularity} along line segments.

This immediately implies the finiteness in~\ref{item:first variation}. The continuity with respect to strong convergence then follows from H\"older's inequality, and the first variation formula follows from dominated convergence.

For \ref{item:W1p bound energy}, we use~\ref{A:quasiconvexity} with $A=0$ and $\phi=\uu$. Since $W(0)\geq 0$ we have $E[\uu]\geq \gamma \int |\nabla \uu|^p\,\dd x$ if $p\geq 2$, and $E[\uu]\geq \gamma \int V_p(\nabla \uu) \,\dd x$ if $p<2$. The claim then follows from Lemma~\ref{lemma:Vp}\,\ref{item:Vp_comparable}.

By the quasiconvexity~\ref{A:quasiconvexity} and the $p$-growth~\ref{item:p growth and Lip for W}, the weak lower semi-continuity~\ref{item:weak lsc} follows from Acerbi--Fusco~\cite{Acerbi-Fusco_semicontinuity}.

\ref{item:relative entropy density Taylor}
follows from Taylor's theorem and that, thanks to~\ref{A:regularity}, $D^2W$ is locally Lipschitz continuous.

Finally, the variant~\ref{item:strong qc in terms of Vp} follows from the strong quasiconvexity~\ref{A:quasiconvexity} and the upper bound in Lemma~\ref{lemma:Vp}\,\ref{item:Vp_comparable}.
\end{proof}

We give a couple of classes of integrands that fit into our setting. In particular, these examples include energy functionals that are not $\lambda$-convex.
\begin{example}
    \begin{enumerate}[label=(\roman*), ref=(\roman*)]
      \item \label{item:ex_Evans}
      \emph{The class of Evans, $p\geq 2$.} 
      Consider $W(\xi) = a|\xi|^2 + b|\xi|^{p} + G(\xi)$ with $a,b>0$, $G\in C^3(\R^{n\times d})$ quasiconvex and non-negative with $|D^2 G(\xi)| \leq C(1+|\xi|^{p-2})$; if $2<p<3$, replace $|\xi|^p$ by $(1+|\xi|^2)^{p/2}$ so that $W\in C^3$.  
      Evans showed in~\cite[Theorem 3]{Evans_QC} that $W$ satisfies both our assumptions~\ref{A:regularity} and~\ref{A:quasiconvexity}.
      \item \label{item:ex_not_convex}
      \emph{A polyconvex integrand with non-convex functional, $p=4$.}
      Let $d=n=2$ and 
      \[
        W(\xi) = \frac12 |\xi|^2 + \frac14 |\xi|^4 + \frac{\kappa}2 (\det \xi)^2 \quad \text{with }\kappa>2.
      \]
      This is a special case of~\ref{item:ex_Evans}, so our assumptions hold.
      But $E$ is not convex on $W^{1,4}(\mathbb{T}^2;\R^2)$.
      Indeed, let $\tau$ be the $1$-periodic function given by $\tau(s)=|s-\frac12|$ for $s\in[0,1]$, let $\lambda>0$, and put $\uu(x):=\lambda\,(\tau(x_1),-\tau(x_2))$ and $\psi(x):=(\tau(x_1),\tau(x_2))$. 
      Almost everywhere, $\nabla \uu+s\nabla\psi$ is diagonal with entries $\pm(\lambda+s)$ and $\pm(\lambda-s)$. 
      Hence
      \[
        E[\uu+s\psi]=\lambda^2+s^2+(\lambda^2+s^2)^2+\tfrac\kappa2\,(\lambda^2-s^2)^2,
      \]
      and the second derivative of this function at $s=0$ is $2+(4-2\kappa)\lambda^2$, which is negative for large $\lambda$. 
      In particular $W$ is not convex, and it does not become convex by adding a null Lagrangian, because a null Lagrangian changes $E$ on $W^{1,4}(\mathbb{T}^2;\R^2)$ only by a constant.
      \item \label{item:ex_not_convexp=2}
      \emph{A polyconvex integrand with non-convex functional and quadratic growth.} 
      Consider
      \[
        W(\xi) = \frac12|\xi|^2 + \Phi(\det \xi)
      \]
      with $\Phi\in C^3(\R)$ convex, $\Phi \geq0$ and $\Phi'$ bounded.  
      One can easily check that~\ref{A:regularity} and~\ref{A:quasiconvexity} hold.
      For $\Phi(s)=\kappa \sqrt{1+s^2}$ with $\kappa>1$, the functional $E$ is not convex on $H^1(\mathbb{T}^2;\R^2)$: with $\uu$ and $\psi$ as in~\ref{item:ex_not_convex}, we have~$E[\uu+s\psi]= \lambda^2+s^2+\kappa\sqrt{1+(\lambda^2-s^2)^2}$ whose second derivative at $s=0$ is $2-2\kappa\lambda^2(1+\lambda^4)^{-1/2}$, which again becomes negative for large $\lambda$.
    \end{enumerate}
\end{example}

\subsection{Young measures}

We briefly recall some basic facts on Young measures.
In our context, a Young measure on $\torus\times(0,T)$ is a weakly-$\ast$ measurable family $\nu=( \nu_{x,t})_{(x,t)\in\torus\times(0,T)}$ of probability measures on $\R^{n\times d}$.
We write 
\[
  \langle \nu_{x,t} , f \rangle := \int_{\R^{n\times d}} f\, \dd \nu_{x,t} \quad \text{for $\nu_{x,t}$-integrable }f \colon \R^{n\times d}\to \R.
\]
We call the integration variable $\xi$.
We say a sequence of measurable maps $z_k\colon\torus\times(0,T)\to\R^{n\times d}$ \emph{generates} $\nu$ if $f(z_k)\stackrel{\ast}{\rightharpoonup}\langle\nu,f\rangle$ weakly-$*$ in $L^\infty(\torus\times(0,T))$ for every continuous $f$ which vanishes at infinity. 
We will use the following facts from the fundamental theorem on Young measures \cite{Ball_fundamental_thm_Young_measures}. 

Let $(z_k)_k$ be bounded in $L^p(\torus\times(0,T);\R^{n\times d})$. Then the following hold.
\begin{enumerate}[label=(Y\arabic*), ref=(Y\arabic*)]
\item \label{item:Y1} 
A subsequence of $(z_k)_k$ generates a Young measure.
\item \label{item:Y2} If $(z_k)_k$ generates $\nu$, if $f$ is continuous, and if $(f(z_k))_k$ is equi-integrable, then $f(z_k)\rightharpoonup\langle\nu,f\rangle$ weakly in $L^1(\torus\times(0,T))$.
\item \label{item:Y3} If $(z_k)_k$ generates $\nu$, if $f\ge0$ is continuous, and if $\zeta\in L^\infty(\torus\times(0,T))$ is non-negative, then
\[
\liminf_{k\to\infty}\int_{\torus\times(0,T)}\zeta\,f(z_k)\,\dd x \, \dd t\;\ge\;\int_{\torus\times(0,T)}\zeta\,\langle\nu,f\rangle \, \dd x\,\dd t.
\]
\item \label{item:Y_lsc}
If $(z_k)_k$ generates $\nu$, if $G\colon\torus\times(0,T)\to\R^{n\times d}$ is bounded and uniformly continuous, and if $\zeta\in L^\infty(\torus\times(0,T))$ is non-negative, then
\[
\liminf_{k\to\infty}\int_{\torus\times(0,T)}\zeta\,V_p(z_k-G) \, \dd x\, \dd t\;\ge\;\int_{\torus\times(0,T)}\zeta\,\langle\nu,V_p(\cdot-G)\rangle\,\dd x \, \dd t.
\]
\end{enumerate}

\subsection{Strong and weak solutions}
We consider classical strong solutions in the following sense.
\begin{definition}[Strong solution]
  We call a map $\UU\colon \torus \times [0,T]\to \R^n$ a \emph{strong solution} of~\eqref{eq:GF} if $\UU$ and $\nabla \UU$ are Lipschitz continuous on $ \torus \times [0,T]$ and the partial differential equation~\eqref{eq:GF} holds almost everywhere in $\torus\times(0,T)$.
\end{definition}

The PDE system~\eqref{eq:GF} is strongly parabolic, as mentioned in Remark~\ref{remark:on_assumptions}. 
Hence, short-time existence of strong solutions follows from Amann~\cite{Amann_Quasilinear} for sufficiently smooth initial data.

To address the question of global existence, we of course need to resort to weak solution concepts. 
We introduce the following Young-measure valued solutions that are characterized by the optimal energy-dissipation relation in the spirit of De~Giorgi~\cite{DeGiorgi_New}.

\begin{definition}[Young-measure De~Giorgi solution]\label{def:Young De Giorgi}
  Let $T\in(0,\infty]$, $\uu_0\in X_p$,
  \begin{align*}
    &\uu \in L^\infty((0,T); W^{1,p}(\torus;\R^n)) \cap  \dot H^1((0,T); L^2(\torus;\R^n)),
  \\&\nu=(\nu_{x,t})_{(x,t)\in \torus\times(0,T)} 
  \text{ be a Young measure, 
  and}
  \\ &e\in L^\infty(0,T).
  \end{align*}
  We call the triple $(\uu,\nu,e)$  a \emph{Young-measure De~Giorgi solution} of~\eqref{eq:GF} with initial condition $\uu_0$ on the time interval $(0,T)$ if $u(0)=u_0$ in $L^2(\torus;\R^n)$ and
  \begin{enumerate}[label=(\roman*), ref=(\roman*)]
    \item \emph{Generating sequence.}
    There exists a sequence $(\vv_k)_k$, bounded in $L^\infty((0,T); W^{1,p}(\torus;\R^n))$ and in $L^\infty_{loc}([0,T'); L^2(\torus;\R^n))$ for every finite $T'\leq T$, such that
    \[
      \vv_k \to \uu \; \text{in $L^{\min\{p,2\}}(\torus\times(0,T'))$ for all finite $T'\leq T$}, \quad \text{$(\nabla \vv_k)_k$ generates $\nu$},
    \]
    \[ \quad E[\vv_k(\cdot)] \stackrel{\ast}{\rightharpoonup} e \; \text{in $L^\infty((0,T))$.}
    \]
    \item \emph{Energy-dissipation inequality.} 
      For almost every $T'\in(0,T)$
      \begin{equation}\label{eq:DeGiorgi}
        e(T') +\frac12 \int_0^{T'} \Big( \lVert \partial_t \uu(t) \rVert^2 + \lVert \div \langle \nu, DW\rangle \rVert^2\Big) \,\dd t \leq E[\uu_0],
      \end{equation}
      where in particular $\div \langle \nu, DW\rangle\in L^2(\torus\times(0,T);\R^n)$.
  \end{enumerate}
  We call $(\vv_k)_k$ a \emph{generating sequence} for $(\uu,\nu,e)$.
  We denote by 
  \[
    \delta e(t):= e(t) - \int \langle \nu_{x,t}, W\rangle \,\dd x
  \]
  the \emph{energy defect}.
\end{definition}

\begin{remark}\label{rem:barycenter}
  Let $(\vv_k)_k$ be a generating sequence and $T'\leq T$ finite. Since $(\nabla \vv_k)_k$ is bounded in $L^\infty((0,T);L^p)$ with $p>1$, the sequences $(\nabla\vv_k)_k$ and $(DW(\nabla \vv_k))_k$ are equi-integrable on $\torus\times(0,T')$. Hence~\ref{item:Y2} and $\vv_k\to\uu$ yield the compatibility 
  \[
  \nabla \uu(x,t)=\langle \nu_{x,t},\xi\rangle \quad \text{for almost every }(x,t)
  \]
  and $DW(\nabla\vv_k)\rightharpoonup\langle\nu,DW\rangle$; moreover,~\ref{item:Y3} with $f=W$ gives $\delta e\geq0$ almost everywhere.
  Definition~\ref{def:Young De Giorgi} does not contain the equation~\eqref{eq:GF}. It is not clear whether the solutions constructed in Theorem~\ref{thm:ex} satisfy $\partial_t\uu=\div\langle\nu,DW\rangle$ in the sense of distributions: the discrete Euler--Lagrange equation involves $\nabla\uu_h$, whereas $\nu$ is generated by $\nabla\tilde\uu_h$.
\end{remark}

\subsection{Main results}

To address the global existence of Young-measure De Giorgi solutions, we use the standard implicit time discretization, called minimizing movements: For a given time-step size $h>0$ and $\uu_0 \in X_p$, we set $\uu_{0}^{(h)}:= \uu_0$ and for $k\geq1$
\begin{equation}\label{eq:MM}
  \uu_k^{(h)} \in \arg\min_{\vv\in X_p} \Big\{ E[\vv]+ \frac1{2h} \lVert \vv - \uu_{k-1}^{(h)}\rVert^2\Big\}.
\end{equation}
Moreover, we denote by $\uu_h$ the piecewise constant interpolation in time
\[
  \uu_h(t) := \uu_{k}^{(h)} \quad \text{for } t\in [kh,(k+1)h),
\]
and by $\tilde \uu_h$ a variational interpolation (cf.~\cite{AGS_book_GradientFlows})
\begin{equation}\label{eq:variational_interpolation}
  \tilde \uu_h(t) \in \arg\min_{\vv\in X_p}\Big\{ E[\vv]+ \frac1{2(t-kh)} \lVert \vv - \uu_{k}^{(h)}\rVert^2\Big\} \quad \text{for }t\in (kh,(k+1)h].
\end{equation}

\begin{theorem}[Global existence]\label{thm:ex}
  Let $\uu_0\in X_p$, and suppose $W$ satisfies~\ref{A:regularity} and~\ref{A:quasiconvexity}.
  Then there exists a Young-measure De~Giorgi solution of~\eqref{eq:GF} with initial datum $\uu_0$ on the time interval $(0,\infty)$.

  More precisely, for every sequence $h\to0$ and every choice of minimizers in~\eqref{eq:MM}, there exists a subsequence and a Young-measure De Giorgi solution $(\uu,\nu,e)$ with  
  \[
    \uu_h \to \uu \quad \text{in }L_{loc}^\infty((0,\infty);L^{\min\{p,2\}}(\torus;\R^n)).
  \]
  Its generating sequence is given by the variational interpolation $\tilde \uu_h$.
\end{theorem}

The next result states the weak--strong uniqueness and stability of our solutions. 

\begin{theorem}[weak--strong uniqueness and stability]\label{thm:ws}
  Let $W$ satisfy~\ref{A:regularity} and~\ref{A:quasiconvexity}.
  Let $\UU$ be a strong solution of~\eqref{eq:GF} on $[0,T]$, and let $(\uu,\nu,e)$ be a Young-measure De~Giorgi solution on $(0,T)$ with initial datum $\uu_0$. 
  We define
  \[
    \eta(x,t,\xi) := W(\xi) -W(\nabla \UU) - DW(\nabla \UU) : (\xi - \nabla \UU),
  \]
  where $\nabla \UU$ is evaluated at $(x,t)$, and define the relative entropy 
  \begin{align}
   \notag \E(t)
   :=E[(\uu,\nu,e)|\UU](t)
   :=& \; e(t) - E[\UU(t)] - \int DW(\nabla \UU(x,t)) : (\nabla \uu(x,t) - \nabla \UU(x,t))\,\dd x
   \\=&\;
     \delta e(t) + \int \langle \nu_{x,t} , \eta(x,t,\cdot) \rangle \dd x.
  \end{align}
  Let $K:=\sup |\nabla \UU|$, and let $\gamma_K>0$ be the constant from Lemma~\ref{lemma:relative entropy density}. 
  Then there exist constants $\mathring{C}, C_\ast,C<\infty$, such that the following hold:
  \begin{enumerate}[label=(\roman*), ref=(\roman*)]
    \item \emph{Coercivity.} For almost every $t\in(0,T)$
    \begin{equation}\label{eq:coercivity}
      \frac{\gamma_K}4 \int \big\langle \nu_{x,t}, V_p(\cdot-\nabla \UU(x,t))\big\rangle \,\dd x \leq \E(t) + \mathring{C}\int V_p(\uu(x,t)-\UU(x,t))\,\dd x.
    \end{equation}
    Moreover, $\tilde \E(t):= \E(t) + C_\ast \lVert \uu(t)-\UU(t)\rVert^2$ satisfies for almost every $t\in(0,T)$
    \begin{equation}\label{eq:coercivity_tilde}
      \frac{\gamma_K}8 \int \big\langle \nu_{x,t}, V_p(\cdot-\nabla \UU(x,t))\big\rangle \,\dd x + \lVert \uu(t)-\UU(t)\rVert^2 
      \leq \tilde \E(t),
    \end{equation}
    \item \emph{Stability.} 
    For almost every $T'\in(0,T)$, and for any $\alpha \in (0,\frac12]$ 
    \begin{align}
     \notag \tilde \E(T') 
      &+\Big(\frac12-\alpha\Big) \int_0^{T'} \! \lVert\partial_t \uu - \partial_t \UU\rVert^2\,\dd t 
      \\&
      \label{eq:relative entropy inequality}
      + \frac12 \int_0^{T'} \!\lVert\div \langle \nu_{\cdot,t}, DW\rangle - \div DW(\nabla \UU(t)) \rVert^2\,\dd t 
      \leq e^{\frac C\alpha T'} \tilde\E_0,
    \end{align}
    where $\tilde \E_0:= \int \eta(x,0,\nabla\uu_0) \,\dd x +C_\ast \lVert\uu_0-\UU(0)\rVert^2$.
  \end{enumerate}
  The constant $\mathring{C}$ only depends on $d$, $p$, $W$, and on the Lipschitz norms of $\UU$ and $\nabla \UU$.
  If $p>2$ the constants $C_\ast$ and $C$ additionally depend on $T$ and on $\max\{E[\uu_0] +\lVert\uu_0-\UU_0\rVert^2,1\}$.

  In particular, if $\uu_0=\UU(0)$, then 
  \[
  \uu(x,t)=\UU(x,t), \; \nu_{x,t}=\delta_{\nabla \UU(x,t)}, \; \delta e(t)=0, \; \text{and} \; \div \langle\nu_{x,t}, DW\rangle = \div DW(\nabla \UU(x,t)) 
  \]
  for almost every $(x,t)\in\torus\times(0,T)$.  Moreover, every generating sequence satisfies $\nabla \vv_k \to \nabla \UU$ strongly in $L^p(\torus\times(0,T))$.
\end{theorem}

A consequence of the two theorems is the strong convergence of minimizing movements as long as a strong solution exists.

\begin{corollary}[Convergence of minimizing movements]
  Assume~\ref{A:regularity} and~\ref{A:quasiconvexity}.
  Let $\UU$ be a strong solution of~\eqref{eq:GF} on $[0,T]$, and let $\uu_h$ be the piecewise constant interpolation of the minimizing movements scheme~\eqref{eq:MM} with initial datum $\uu_0=\UU(0)$.
  Then, as $h\to0$, 
  \[
    \uu_h(t)\to \UU(t) \quad \text{strongly in }W^{1,p} \quad \text{and}\quad E[\uu_h(t)] \to E[\UU(t)]
  \]
  for all $t\in[0,T]$.
\end{corollary}

\begin{proof}
  By Theorem~\ref{thm:ex}, every subsequence of $h\to0$ has a further subsequence along which $\uu_h\to\uu$ in $L^\infty((0,T);L^{\min\{p,2\}})$, where $(\uu,\nu,e)$ is a Young-measure De~Giorgi solution with initial datum $\UU(0)$ and generating sequence $\tilde\uu_h$. By Theorem~\ref{thm:ws}, $\uu=\UU$ and $\nu=\delta_{\nabla\UU}$. Since the limit is unique, these convergences hold along the whole sequence, and by Step~3 of the proof of Theorem~\ref{thm:ex} also $\partial_t\hat\uu_h\rightharpoonup\partial_t\UU$ and $\div DW(\nabla\tilde\uu_h)\rightharpoonup\div DW(\nabla\UU)$ in $L^2(\torus\times(0,T))$.
  Fix $t\in(0,T]$. Since $E[\uu_h(t)]\leq E[\uu_0]$, the maps $\uu_h(t)$ are bounded in $W^{1,p}$, so $\uu_h(t)\rightharpoonup\UU(t)$ in $W^{1,p}$ and, by compactness, $\uu_h(t)\to\UU(t)$ in $L^{\max\{p,2\}}$ if $p\geq2$ and in $L^p$ if $p<2$. Hence $E[\UU(t)]\leq\liminf_h E[\uu_h(t)]$ by Lemma~\ref{lemma:relative entropy density}\,\ref{item:weak lsc}.
  Conversely, with $k$ such that $t\in[kh,(k+1)h)$, \eqref{eq:pf_thm1_discrete_EDI} and the weak lower semi-continuity of the dissipation on $(0,t-\eps)$ for any $\eps>0$ give
  \[
    \limsup_{h\to0}E[\uu_h(t)]\leq E[\uu_0]-\frac12\int_0^t\Big(\lVert\partial_t\UU\rVert^2+\lVert\div DW(\nabla\UU)\rVert^2\Big)\,\dd t=E[\UU(t)],
  \]
  where the last identity is the energy identity of the strong solution. Thus $E[\uu_h(t)]\to E[\UU(t)]$.
  Finally, the G{\aa}rding inequality (Lemma~\ref{lemma:garding}) with $A=\nabla\UU(t)$ and $\phi=\uu_h(t)-\UU(t)$ gives
  \begin{multline*}
    \frac{\gamma_K}4\int V_p(\nabla\uu_h(t)-\nabla\UU(t))\,\dd x\leq E[\uu_h(t)]-E[\UU(t)]\\-\int DW(\nabla\UU(t)):(\nabla\uu_h(t)-\nabla\UU(t))\,\dd x+\mathring{C}\int V_p(\uu_h(t)-\UU(t))\,\dd x\to0,
  \end{multline*}
  so $\uu_h(t)\to\UU(t)$ in $W^{1,p}$ by Lemma~\ref{lemma:Vp}\,\ref{item:Vp_upgrade weak to strong}.
\end{proof}

\section{Proof of Theorem~\ref{thm:ex}: Existence}

To analyze the minimizing movements scheme~\eqref{eq:MM}, we first adapt to our setting the abstract theory of De~Giorgi (see~\cite[Chapter 3]{AGS_book_GradientFlows} for the general framework).
For an arbitrary given configuration $\uu\in X_p$ and time-step size $\tau>0$, we consider the one-step minimizing movement
\[
  \min_{\vv \in X_p} \Big\{ E[\vv] + \frac{1}{2\tau} \lVert \vv - \uu\rVert^2 \Big\}.
\]
We denote the set of minimizers by $J_\tau(\uu)$.
Recall that throughout, $\lVert\cdot \rVert$ denotes the $L^2$-norm. 
\begin{lemma}\label{lemma:MM_1step}
  Assume~\ref{A:regularity} and~\ref{A:quasiconvexity}, and let $\uu \in X_p$.
  \begin{enumerate}[label=(\roman*), ref=(\roman*)]
      \item \label{item:MM ELG}
      For every $\tau>0$ the set $J_\tau(\uu)$ is not empty, and every $\vv \in J_\tau(\uu)$ satisfies 
      \[
        \frac{\vv - \uu}{\tau}
        =\div DW(\nabla \vv) \text{ distributionally},
        \quad
        E[\vv] \leq E[\uu], 
        \quad 
        \lVert \vv-\uu\rVert^2 
        \leq 2\tau E[\uu].
      \]
      \item \label{item:MM monotonicity}
      If $0<\tau_1< \tau_2$ and $\vv_i \in J_{\tau_i}(\uu)$, then $\lVert \vv_1-\uu \rVert\leq \lVert \vv_2-\uu\rVert$ while $E[\vv_2] \leq E[\vv_1].$
      \item \label{item:MM EDI}
      Let $h>0$, then there is a measurable family $(\tilde \uu(\tau))_{\tau\in (0,h]}$ with $\tilde \uu(\tau)\in J_\tau(\uu)$, where $\tilde\uu(h)\in J_h(\uu)$ can be prescribed arbitrarily, such that  
      \begin{equation}\label{eq:DeGiorgi_1step}
        E[\tilde\uu(h)] 
        + \frac1{2h} \lVert \tilde\uu(h) -\uu\rVert^2 
        + \frac12 \int_0^h \lVert \div DW(\nabla \tilde \uu(\tau)) \rVert^2 \,\dd \tau \leq E[\uu].
      \end{equation}
  \end{enumerate}
\end{lemma}

The proof is by now standard and mostly contained in~\cite[Chapter 3]{AGS_book_GradientFlows}. We include the short argument for a self-contained presentation.

\begin{proof}
  \step{Argument for~\ref{item:MM ELG}.}
  Let $(v_j)_j$ be a minimizing sequence. 
  Comparison with $\vv=\uu$ shows that 
  $E[v_j]+\frac1{2\tau} \lVert v_j-\uu \rVert^2\leq E[\uu]+1$ for large $j$. 
  By Lemma~\ref{lemma:relative entropy density}\,\ref{item:W1p bound energy}, $(v_j)$ is bounded in $W^{1,p}$ and in $L^2$. 
  So a subsequence converges weakly in $W^{1,p}$ and weakly in $L^2$, and its limit is a minimizer by Lemma~\ref{lemma:relative entropy density}\,\ref{item:weak lsc} and by the weak lower semi-continuity of the $L^2$-norm. 
  The Euler--Lagrange equation is justified by Lemma~\ref{lemma:relative entropy density}\,\ref{item:first variation}.
  The two inequalities follow from the comparison with $\uu$, since $E\geq0$.

  \step{Argument for~\ref{item:MM monotonicity}.}
  Let $V(\tau)$ be the minimal value of $E[\cdot]+\frac1{2\tau}\lVert \cdot - \uu\rVert^2$, and let $d_i:=\lVert v_i-\uu \rVert$. Using $v_1$ as a competitor for $\tau_2$ and $v_2$ as a competitor for $\tau_1$ gives
  \begin{equation}\label{eq:V}
    d_1^2\,\frac{\tau_2-\tau_1}{2\tau_1\tau_2} \leq V(\tau_1)-V(\tau_2)\leq d_2^2\,\frac{\tau_2-\tau_1}{2\tau_1\tau_2}.
  \end{equation}
  Hence $d_1\le d_2$. 
  Moreover, $E[v_2]+\frac1{2\tau_2}d_2^2\leq E[v_1]+\frac1{2\tau_2}d_1^2$ by the minimality of $v_2$, so $E[v_2]\leq E[v_1]$.

  \step{Argument for~\ref{item:MM EDI}.}
  Let $d^+(\tau):=\sup\{\lVert \vv-\uu \rVert : \vv\in J_\tau(\uu)\}$ 
  and $d^-(\tau):=\inf\{\lVert \vv-\uu \rVert : \vv\in J_\tau(\uu)\}$. 
  By~\ref{item:MM monotonicity}, 
  $d^-(\tau_1)\le d^+(\tau_1)\leq d^-(\tau_2)$ for $\tau_1<\tau_2$. So $d^-$ is non-decreasing, and $d^+=d^-$ at every point of continuity of $d^-$, that is, outside a countable set. By \eqref{eq:V} and~\ref{item:MM ELG}, $V$ is non-increasing and locally Lipschitz on $(0,\infty)$. Dividing \eqref{eq:V} by $\tau_2-\tau_1$ and letting $\tau_2\downarrow\tau_1$, respectively $\tau_1\uparrow\tau_2$, we find $V'(\tau)=-d^+(\tau)^2/(2\tau^2)$ at every point of continuity of $d^-$. Hence, for $0<\eps<h$,
  \[
    V(\eps)-V(h)=\int_\eps^h\frac{d^+(\tau)^2}{2\tau^2}\dd\tau.
  \]
  We have $V(\eps)\to E[\uu]$ as $\eps\to0$. 
  Indeed, $V(\eps)\leq E[\uu]$, and if $v_\eps\in J_\eps(\uu)$, then $v_\eps\to \uu$ in $L^2$ and $(v_\eps)_\eps$ is bounded in $W^{1,p}$ by~\ref{item:MM ELG} and Lemma~\ref{lemma:relative entropy density}\,\ref{item:W1p bound energy} so that $\liminf_{\eps\to0}V(\eps)\geq\liminf_{\eps\to0}E[v_\eps]\geq E[\uu]$ by Lemma~\ref{lemma:relative entropy density}\,\ref{item:weak lsc}. 
  Since $V(h)=E[\tilde\uu(h)]+\frac1{2h}\lVert \tilde\uu(h)-\uu \rVert^2$ for any $\tilde\uu(h)\in J_h(\uu)$, we obtain De~Giorgi's identity
  \begin{equation}\label{eq:DGid}
    E[\tilde\uu(h)]+\frac1{2h}\lVert \tilde\uu(h)-\uu \rVert^2+\frac12\int_0^h\frac{d^+(\tau)^2}{\tau^2}\dd\tau=E[\uu].
  \end{equation}
  Now we choose a (strongly Bochner) measurable selection $(\tilde \uu(\tau))_{\tau\in(0,h)}$ with $\tilde \uu (\tau)\in J_\tau(\uu) \subset L^q(\torus)$ with $q=\max\{p,2\}$ as mentioned in passing in~\cite{lauxBrakkesInequalityThresholding2020}, see~\cite[Appendix B]{abelsWeakSolutionsSharp2025} for a detailed construction. 
  By~\ref{item:MM ELG}, we can then bound from below the integrand on the left by
  \[
    \frac{d^+(\tau)^2}{\tau^2} 
    \geq
     \frac{\lVert\tilde\uu(\tau) - \uu\rVert^2}{\tau^2} 
    =\lVert\div DW(\nabla\tilde \uu(\tau)) \rVert^2
  \]
  and \eqref{eq:DeGiorgi_1step} follows from~\eqref{eq:DGid}.
\end{proof}

Note that one can completely avoid the measurability issue by selecting just one ``good'' time $\sigma$ in the interval $(0,h)$ such that $d^+(\sigma)/\sigma$ is at most average, i.e.,
  \[
    \frac1h\int_0^h\frac{d^+(\tau)^2}{\tau^2}\dd\tau 
    \geq \frac{d^+(\sigma)^2}{\sigma^2} 
    \geq \frac{\lVert\tilde \uu(\sigma)-\uu\rVert^2}{\sigma^2}= \lVert \div DW(\nabla\tilde\uu(\sigma))\rVert^2,
  \]
  where $\tilde \uu(\sigma)\in J_\sigma(\uu)$ is arbitrary, and then replace $\tilde \uu(\tau)$ by the constant map $\tilde \uu(\sigma)$ for $\tau \in (0,h]$.

\begin{proof}[Proof of Theorem~\ref{thm:ex}]
  \step{Step 1: The scheme.}
  Let $h>0$ and let $\uu_k=\uu_k^{(h)}$ be given by the minimizing movements scheme~\eqref{eq:MM} with piecewise constant interpolation $\uu_h(t)$, and let $\tilde \uu_h(t)$ be De~Giorgi interpolations~\eqref{eq:variational_interpolation}, chosen such that $\tilde\uu_h(kh)=\uu_{k}$;
  both exist by Lemma~\ref{lemma:MM_1step}\,\ref{item:MM ELG}.
  It is also convenient to introduce the piecewise linear interpolations $\hat \uu_h(t)$.
  Summing~\eqref{eq:DeGiorgi_1step} over the time steps yields for every $k\in \N$
  \begin{equation}\label{eq:pf_thm1_discrete_EDI}
    E[\uu_k]
        + \frac12 \int_0^{kh} \Big(\lVert \partial_t \hat\uu_h\rVert^2
        + \lVert \div DW(\nabla \tilde \uu_h) \rVert^2 \Big) \,\dd t \leq E[\uu_0].
  \end{equation}
  By Lemma~\ref{lemma:MM_1step}\,\ref{item:MM ELG} and~\ref{item:MM monotonicity}, for $t\in (kh,(k+1)h]$,
  \begin{align}
    \label{eq:pf_thm1_energy_bounds}
    E[\uu_{k+1}] \leq E[\tilde \uu_h(t)] \leq E[\uu_{k}] \leq E[\uu_0],
    \\
    \label{eq:pf_thm1_dist_bounds}
    \max\big\{ \lVert \uu_h(t)-\uu_{k}\rVert^2,\lVert \tilde \uu_h(t)-\uu_{k}\rVert^2,\lVert \hat\uu_h(t)-\uu_{k}\rVert^2\big\}\leq 2h E[\uu_0].
  \end{align}
  For $T'\in (kh,(k+1)h]$, using $E[\tilde\uu_h(T')]\leq E[\uu_k]$ and~\eqref{eq:pf_thm1_discrete_EDI} with $k+1$ in place of $k$, we get
  \begin{equation}
    \label{eq:pf_thm1_DeGiorgi_inequality}
    E[\tilde \uu_h(T')]
        + \frac12 \int_0^{T'} \Big(\lVert \partial_t \hat\uu_h\rVert^2
        + \lVert \div DW(\nabla \tilde \uu_h) \rVert^2 \Big) \,\dd t \leq E[\uu_0] + E[\uu_k]-E[\uu_{k+1}].
  \end{equation}
  
  \step{Step 2: Compactness.}
  By~\eqref{eq:pf_thm1_energy_bounds}--\eqref{eq:pf_thm1_DeGiorgi_inequality}, the maps $\uu_h$, $\tilde\uu_h$, and $\hat \uu_h$ are bounded in $L^\infty((0,\infty); W^{1,p})$ and in $L^\infty_{loc}([0,\infty);L^2)$, and $\lVert \hat \uu_h(t) - \hat \uu_h(s)\rVert \leq \sqrt{2E[\uu_0]} \sqrt{t-s}$ for any $0\leq s\leq t$.
  Let $q:=\min \{p,2\}$.
  By Arzel\`a--Ascoli and the compact embedding of $W^{1,p}$ into $L^q$, for any sequence $h\to0$ there exists a subsequence and a map $\uu\in H^1_{loc}([0,\infty);L^2)$ with $\uu(0)=\uu_0$ such that the piecewise linear interpolation converges: $\hat \uu_h \to \uu$ in $C_{loc}([0,\infty);L^q)$ and $\partial_t \hat \uu_h \rightharpoonup \partial_t \uu$ in $L^2$. 
  By~\eqref{eq:pf_thm1_dist_bounds}, also the other interpolations converge to the same limit, in $L^\infty_{loc}((0,\infty); L^q)$. 
  By~\eqref{eq:pf_thm1_energy_bounds} and~\ref{item:Y1} as well as~\eqref{eq:pf_thm1_DeGiorgi_inequality}, after passage to a subsequence if necessary, $ (\nabla \tilde \uu_h)_h $  generates a Young measure $\nu$, and $E[\tilde \uu_h(\cdot)]\stackrel{\ast}{\rightharpoonup} e$ in $L^\infty$ for some $e\in L^\infty$.
  So $\tilde \uu_h$ is a generating sequence for $(\uu,\nu,e)$.

  \step{Step 3: Convergence.}
  We now show that the limit $(\uu,\nu,e)$ obtained in Step 2 is indeed a Young-measure De Giorgi solution.
  We have $\partial_t \hat \uu_h \rightharpoonup \partial_t\uu$ and $\div DW( \nabla \tilde \uu_h) \rightharpoonup \div\langle \nu,DW\rangle$ in $L^2$ (by Remark~\ref{rem:barycenter} and the bound in~\eqref{eq:pf_thm1_DeGiorgi_inequality}), so testing~\eqref{eq:pf_thm1_DeGiorgi_inequality} with a non-negative continuous test function $\zeta$ with compact support, passing to the limit $h\to0$ and localizing the test function, we obtain~\eqref{eq:DeGiorgi} for almost every $T'\in(0,\infty)$.
  Here the error term in~\eqref{eq:pf_thm1_DeGiorgi_inequality} is harmless: writing $k(T')$ for the $k$ with $T'\in(kh,(k+1)h]$, we have $\int_0^\infty\zeta(T')\big(E[\uu_{k(T')}]-E[\uu_{k(T')+1}]\big)\,\dd T'\leq h\lVert\zeta\rVert_\infty E[\uu_0]\to0$.
\end{proof}

\section{A G{\aa}rding Inequality}

In our non-convex case, it is not obvious that the relative entropy is coercive.
However, the following G{\aa}rding inequality gives us precisely the desired coercivity.

\begin{lemma}[G{\aa}rding inequality]\label{lemma:garding}
  Assume~\ref{A:regularity} and~\ref{A:quasiconvexity}.
  Let $K<\infty$, let~$\gamma_K$ be the constant from Lemma~\ref{lemma:relative entropy density}, and let $\omega\colon[0,\infty)\to[0,\infty)$ be non-decreasing with $\omega(r)\to0$ as $r\to0$. 
  Then there is a constant $\mathring{C}$, which depends only on $d$, $n$, $p$, $W$, $K$, and $\omega$, with the following property. 
  If $A\colon \torus \to \R^{n\times d}$ is uniformly bounded by $K$ and has modulus of continuity $\omega$, then
  \begin{align}\label{eq:garding}
    \int \Big( 
        W(A + \nabla \phi) - W(A) - DW(A): \nabla \phi
    \Big) \, \dd x 
    \geq \frac{\gamma_K}4 \int V_p(\nabla \phi)\,\dd x - \mathring{C} \int V_p(\phi)\,\dd x
  \end{align}
  for all $\phi \in W^{1,p}(\torus;\R^n)$.
\end{lemma}

The idea is simple: In Step 1 we show that by Lemma~\ref{lemma:relative entropy density}\,\ref{item:strong qc in terms of Vp}, the estimate holds on small cubes (depending on $A$).
We tile the torus with shifted copies of such small cubes. 
In Step 2, by a pigeonhole argument, by suitably shifting the tiling, we make sure that there is only little energy concentrated near the faces of the cubes.
This allows us, in Step 3, to approximate a general test function $\phi$ with a test function that vanishes on the faces of the cubes, and apply the local version on each small cube.

\begin{proof}
  Fix~$A$ and~$\phi$ as in the statement of the lemma and set~$g(x,\xi) := g_{A(x)}(\xi)$ with $g_A$ from~\eqref{eq:def g} so that the left-hand side of~\eqref{eq:garding} is $\int g(x,\nabla \phi)\,\dd x$. 
  Due to the regularity assumptions on~$A$ and Lemma~\ref{lemma:relative entropy density}\,\ref{item:relative entropy density Taylor}, we have
  \begin{equation}\label{eq:proof_Garding_g}
    |g(x,\xi)|\leq L_K V_p(\xi)\quad \text{and}\quad
    |g(x,\xi)-g(y,\xi)| \leq \vartheta_K(\omega(|x-y|)) V_p(\xi)
  \end{equation}
  for all $x,y\in \torus$ and all $\xi\in \R^{n\times d}$.

  \step{Step 1: Small cubes.}
  Fix $r\in(0,1)$ such that $\vartheta_K(\omega(r\sqrt{d}))<\gamma_K/2$, and let $Q=a+r(0,1)^d$ be a cube of side length $r$. 
  We claim that
  \begin{equation}\label{eq:local Garding}
    \int_{Q} g(x,\nabla \psi)\,\dd x 
    \geq \frac{\gamma_K}2 \int_{Q} V_p(\nabla \psi) \, \dd x \quad \text{for all }\psi \in W^{1,p}_0(Q;\R^n).
  \end{equation}
  Indeed, let $x_0\in Q$ and $A_0:=A(x_0)$.
  The diameter of $Q$ is $r\sqrt{d}$, so~\eqref{eq:proof_Garding_g} and the choice of $r$ gives $g(x,\xi) \geq g_{A_0}(\xi) - \frac{\gamma_K}2 V_p(\xi)$ for all $x\in Q$ and all $\xi\in \R^{n\times d}$. 
  Since $\psi=0$ outside of $Q$, $\int_Q \nabla \psi \,\dd x=0$, and $|A|\leq K$, the estimate from~Lemma~\ref{lemma:relative entropy density}\,\ref{item:strong qc in terms of Vp} gives
  \[
    \int_{Q} g_{A_0}(\nabla \psi)\,\dd x 
    = 
    \int\big( W(A+\nabla \psi)-W(A)\big)\,\dd x 
    \geq \gamma_K\int V_p(\nabla \psi)\,\dd x,
  \]
  which proves the claim~\eqref{eq:local Garding}.

  \step{Step 2: A smart grid.}
  Decreasing $r$ if necessary, we may assume $r=\frac1N$ for some $N\in \N$.
  We tile the torus $\torus$ with a grid of cubes 
  \[
    Q_i := r(i+[0,1)^d), \quad i\in \{0,\ldots,N-1\}^d.
  \]
  Let $M\in \N$ to be chosen later.
  We shift the cubes in the transversal direction $e=(1,\ldots,1) \in \R^d$ by the fraction $r\frac{k}M$ with $k\in\{0,\ldots,M-1\}$:
  \[
    Q^k_i := r\big(\tfrac{k}Me+i+[0,1)^d\big), \quad i\in \{0,\ldots,N-1\}^d,
  \]
  set $\delta:=\frac{r}{4M}>0$, and define the $\ell^\infty$ $\delta$-neighborhood of the faces
  \[
    \Sigma_k:=\big\{ x\in \torus \colon \dist(x_\alpha-r\tfrac{k}M,r\Z) < \delta \text{ for some } \alpha \in \{1,\ldots, d\}\big\}.
  \]
  Since $2\delta<\frac{r}M$, for any fixed coordinate $\alpha\in\{1,\ldots,d\}$, the sets 
  \[
    \big\{x\in \torus \colon \dist(x_\alpha-r\tfrac{k}M,r\Z) <\delta\big\},\quad k=0,\ldots,M-1
  \]
  are pairwise disjoint.
  Hence, every point in $\torus$ lies in at most $d$ of the sets $\Sigma_k$.
  Therefore, there exists some $k\in \{0,\ldots,M-1\}$ such that
  \begin{equation}\label{eq:small energy grid}
    \int_{\Sigma_k} V_p(\nabla \phi)\,\dd x 
    \leq \frac{d}{M} \int V_p(\nabla \phi)\,\dd x.
  \end{equation}
  We fix such a $k$ and write $\Sigma:= \Sigma_k$ and $Q_i:=Q_i^k$.

  \step{Step 3: Cut-off.}
  Define the cut-off function $\rho_i(x):= \min\{1,\tfrac1\delta \dist_\infty(x,\torus\setminus Q_i)\}$, where $\dist_\infty$ is the distance in the $\ell^\infty$-norm.
  Then $\rho_i$ is Lipschitz with $0\leq \rho_i\leq 1$ and $|\nabla \rho_i|\leq \tfrac1\delta$, it vanishes outside $Q_i$, and $\rho_i=1$ on $Q_i\setminus \Sigma$.
  We apply~\eqref{eq:local Garding} on the cube $Q=Q_i$ with $\psi=\rho_i\phi \in W^{1,p}_0(Q;\R^n)$.
  In the interior region $Q_i\setminus \Sigma$, we have $\nabla \psi = \nabla \phi$ so that after splitting the integrals, reordering, and discarding a non-negative term we have
  \begin{equation}\label{eq:Garding with one cutoff}
    \frac{\gamma_K}2 \int_{Q_i\setminus \Sigma}
    V_p(\nabla \phi)
    \leq \int_{Q_i\setminus \Sigma} 
      g(x,\nabla \phi)
    \, \dd x 
    +
    \int_{Q_i\cap \Sigma }
      g(x,\nabla \psi)
    \,\dd x.
  \end{equation}
  
  Now we need to control the error in the cut-off layer:
  On $Q_i\cap \Sigma$ we have $|\nabla \psi| \leq |\nabla \phi| +\tfrac1\delta |\phi|$.  Since $\delta<1$, using Lemma~\ref{lemma:Vp}\,\ref{item:Vp_almost triangle inequality}, this yields
  $
    V_p(\nabla \psi) \leq 2^q (V_p(\nabla \phi) + \frac1{\delta^q} V_p(\phi))
  $
  with $q=\max\{p,2\}$. 
  Combining this with~\eqref{eq:proof_Garding_g} gives
  \[
    g(x,\nabla\psi) \leq 2^q L_K \Big(V_p(\nabla \phi)+ \frac{1}{\delta^q} V_p(\phi)\Big) \quad \text{on } Q_i\cap \Sigma
  \]

  Plugging this into~\eqref{eq:Garding with one cutoff}, adding in the missing layer on both sides, summing over $i \in \{0,\ldots,N-1\}^d$, and using $-\int_\Sigma g(x,\nabla\phi)\,\dd x\leq L_K\int_\Sigma V_p(\nabla\phi)\,\dd x$ by~\eqref{eq:proof_Garding_g} gives
  \[
    \frac{\gamma_K}2
    \int
      V_p(\nabla \phi)
    \,\dd x
    \leq
      \int
        g(x,\nabla \phi)
      \,\dd x
      + \Big((2^q+1) L_K +\frac{\gamma_K}2\Big)
      \int_\Sigma 
        V_p(\nabla \phi)
      \,\dd x
      +2^qL_K\frac{1}{\delta^q} 
      \int_\Sigma 
        V_p(\phi)
      \, \dd x.
  \]
  Now choose $M$ to be the smallest integer larger than $\frac{4d}{\gamma_K} \big( (2^q+1)L_K+\tfrac{\gamma_K}{2}\big)$.
  With this choice, due to the smallness~\eqref{eq:small energy grid}, the second right-hand side term is at most $\frac{\gamma_K}4 \int V_p(\nabla \phi) \, \dd x$ and can be absorbed; hence~\eqref{eq:garding} follows with $\mathring{C}=2^qL_K \tfrac{1}{\delta^q}= 2^q L_K (4MN)^q$.
\end{proof}

Step 1 in the above proof is Zhang's observation that strong quasiconvexity can be localized on small sets along a continuous field~\cite{Zhang_remarks}.
In~\cite[Theorem 11]{Koumatos-Spiritou_quasiconvex-elastodynamics} (see also the corrigendum~\cite{Koumatos-Spirito_corrigendum}), an inequality of this type is shown, for integrands of $p$-growth, for Young measures generated by gradients, at almost every time. 
In the proof there, the width of the cut-off layers is chosen by means of the equi-integrability of a suitable generating sequence. 
Here, instead, the grid is chosen by the pigeonhole argument~\eqref{eq:small energy grid}. 
The grid then depends on the test function $\phi$ (via the shift) but the constants in the resulting inequality are uniform.
The inequality therefore holds for every map $\phi\in W^{1,p}$, in particular for maps whose gradients concentrate, and we can apply it at every time with the same constant.
For $p\geq2$, a G{\aa}rding inequality for all test functions, with lower-order terms in negative Sobolev norms, is also proved in~\cite[Theorem~2]{KoumatosVikelis} (for general $\mathcal{A}$-free fields) by a compactness argument.

\section{Proof of Theorem~\ref{thm:ws}: Weak--Strong Uniqueness and Stability}
We now turn to the proof of the weak--strong uniqueness and stability principle.
The idea is to prove a differential inequality of the form $\frac{\dd}{\dd t}\tilde \E(t) \leq C \tilde \E(t)$. 
Formally, this is easy to see: if both $\uu$ and $\UU$ were strong solutions, we could simply differentiate and then complete two squares.
To carry this out in our case of Young-measure De Giorgi solutions, we instead derive an integral version of this differential inequality only using the De Giorgi inequality~\eqref{eq:DeGiorgi}.



 
\begin{proof}[Proof of Theorem~\ref{thm:ws}]
Let $\UU$ be a strong solution on $[0,T]$ and $(\uu,\nu,e)$ a Young-measure De Giorgi solution on $(0,T)$. 
  \step{Step 1: Relative entropy inequality.}
  We claim that for almost every $T'\in(0,T)$ we have the following relative entropy inequality with an error term:
  \begin{align}
    \notag 
    \E(T') 
    &+ \frac12
    \int_0^{T'} 
      \lVert \partial_t \uu - \partial_t \UU \rVert^2 
    \, \dd t
    + \frac12
    \int_0^{T'} 
      \lVert \div \langle \nu, DW\rangle -\div DW(\nabla \UU) \rVert^2 
    \, \dd t
    \\&
    \label{eq:relative entropy inequality w error 1}
    \leq 
    \E_0 
    + 
    \int_0^{T'}
      \int
        \nabla \partial_t \UU  
        :
        \big\langle  
          \nu,
          DW(\xi) - DW(\nabla\UU) - D^2W(\nabla \UU) (\xi-\nabla \UU)
        \big\rangle
      \,\dd x
    \, \dd t 
     \\&
    \label{eq:relative entropy inequality w error 2}
    \leq 
    \E_0 
    + 
    L_K M
    \int_0^{T'}
      \int
        \big\langle 
          \nu_{x,t},
          V_p(\xi-\nabla \UU)
        \big\rangle
      \,\dd x
    \,\dd t,
  \end{align}
  where $L_K$ is the constant from Lemma~\ref{lemma:relative entropy density} with
  $
    K:=  \lVert \nabla \UU \rVert_{\infty},
  $ 
  and 
  $
    M:=\lVert \nabla \partial_t \UU \rVert_{\infty}
  $.
  Indeed, writing $\E(t)$ in form of
  \[
    \E(t)= 
    e(t) 
    - \int 
        S(t) : \nabla \uu(t) 
      \, \dd x
    + \int
        \big( S(t) : \nabla \UU(t)-W(\nabla \UU(t)) \big)
      \,\dd x
    \]
    with $S(t)=DW(\nabla\UU(t))$ denoting the stress of the strong solution,
    we use the energy-dissipation inequality~\eqref{eq:DeGiorgi} for the first term and the product rule for the two integrals.
    In fact, it is easy to see that the last integral is Lipschitz in $t$ with almost everywhere time derivative
    $
      \int  \partial_t S : \nabla \UU\,\dd x.
    $
    The product rule for $t\mapsto\int S(t):\nabla\uu(t)\,\dd x=-\int\div S(t)\cdot\uu(t)\,\dd x$ is justified since $S$ is Lipschitz in time with values in $L^\infty$, $\div S\in L^\infty$, and $\uu\in L^\infty((0,T);W^{1,p})\cap \dot H^1((0,T);L^2)$ with $\uu(0)=\uu_0$; this is where the initial condition enters, through $\E_0=\int\eta(x,0,\nabla\uu_0)\,\dd x$.
    For almost every $T'\in (0,T)$ this gives
    \[
      \E(T') 
      \leq \E_0 +
      \int_0^{T'} 
        \Big(
          -\frac12 \lVert \partial_t \uu \rVert^2
          -\frac12 \lVert \div \langle \nu,DW\rangle \rVert^2
          + \int \div S \cdot \partial_t \uu \,\dd x 
          - \int \partial_t S : (\nabla \uu - \nabla \UU) \,\dd x
        \Big)
      \,\dd t.
    \]
    Now we complete the squares: we apply the basic identity in general Hilbert spaces 
    \[
      -\frac12 |a|^2 -\frac12|\tilde a|^2 + (a,b) = -\frac12|a-b|^2 -\frac12|\tilde a - b|^2 -  (\tilde a-b,b)
    \]
    to our case of $L^2$ with $a=\partial_t \uu$, $\tilde a = \div \langle \nu,DW\rangle$, and $b = \div S $. Using $\div S = \div DW(\nabla \UU)= \partial_t \UU$, the squares have the desired form, and thanks to the regularity of the strong solution $\UU$, the additional term can be written as
    \[
      -\int_0^{T'} 
       \big( \div \langle \nu,DW\rangle -\div S , \div S \big)
      \, \dd t 
      = 
      -\int_0^{T'} 
        \int \big( \langle \nu,DW\rangle - S \big) : \nabla  \div S 
        \, \dd x
      \, \dd t.
    \]
    Using once more $\div S = \partial_t \UU$, we obtain~\eqref{eq:relative entropy inequality w error 1}.

    By the Taylor-estimate in Lemma~\ref{lemma:relative entropy density}\,\ref{item:relative entropy density Taylor}, the integral in~\eqref{eq:relative entropy inequality w error 1} is indeed estimated from above by the integral in~\eqref{eq:relative entropy inequality w error 2}.

    \step{Step 2: Coercivity.}
    Let $\mathring{C}$ be the constant from the G{\aa}rding Lemma~\ref{lemma:garding} with $K$ from Step~1 and $\omega(r)=\ell r$ with $\ell:=\|\nabla^2 \UU\|_\infty$.
    We apply the G{\aa}rding inequality to $A=\nabla \UU(t)$ and $\phi = \vv_k(t)-\UU(t)$ for a.e.\ $t\in (0,T)$ and all $k\in \N$ and reorder terms to
    \begin{align}
      \notag \frac{\gamma_K}{4} \int V_p\big(\nabla \vv_k(t)-\nabla \UU(t)\big) \, \dd x
      &\leq
      E[\vv_k(t)] - E[\UU(t)] - \int DW(\nabla \UU(t)) : \big( \nabla \vv_k(t) - \nabla \UU(t)\big)\,\dd x
      \\&
      \label{eq:pf_ws!_garding}\quad+ \mathring{C} \int V_p\big(\vv_k(t)-\UU(t)\big)\, \dd x.
    \end{align}
    Now we test this with a non-negative function $\zeta\in C([0,T])$ and pass to the limit $k\to \infty$.
    On the right-hand side we use $E[\vv_k(\cdot)]\stackrel{\ast}{\rightharpoonup} e$, $\nabla \vv_k \rightharpoonup \nabla \uu$, and $\vv_k\to \uu$ (cf.\ Definition~\ref{def:Young De Giorgi}) together with Vitali's convergence theorem: $V_p(z)\leq \min\{|z|^2,|z|^p\}$ if $p<2$ and $V_p(z)\leq c_p(|z|^2+|z|^p)$ if $p\geq2$ by Lemma~\ref{lemma:Vp}\,\ref{item:Vp_comparable}, and for $p>2$ the convergence $\vv_k\to\uu$ in $L^2$ upgrades to $L^p(\torus\times(0,T))$ by interpolation with the bound in $L^\infty((0,T);W^{1,p})$; the limit is
    \[
      \int_0^T 
        \zeta(t) \Big(\E(t) +\mathring{C} \int V_p\big(\uu(t)-\UU(t)\big)\,\dd x\Big)
      \,\dd t.
    \]
    For the left-hand side we use the lower semi-continuity~\ref{item:Y_lsc} with $A=\nabla \UU$:
    \[
      \liminf_{k\to \infty} 
        \int_0^T 
          \int 
            \zeta(t) V_p(\nabla \vv_k(t)-\nabla \UU(t))
          \, \dd x 
        \, \dd t 
      \geq 
      \int_0^T 
        \int 
          \zeta(t) \big\langle \nu_{x,t}, V_p(\cdot-\nabla \UU(t))\big\rangle
        \, \dd x 
      \, \dd t 
    \]
    Since $\zeta\geq0$ was arbitrary, the claimed coercivity~\eqref{eq:coercivity} follows.

    \step{Step 3: The lower-order term.}
    If $p\leq2$, $V_p(\xi)\leq |\xi|^2$ by Lemma~\ref{lemma:Vp}\,\ref{item:Vp_comparable}; so~\eqref{eq:coercivity} implies~\eqref{eq:coercivity_tilde} with $C_\ast = \mathring{C}+1$.

    Now let $p>2$. 
    Lemma~\ref{lemma:Vp}\,\ref{item:Vp_comparable} gives $|\xi|^p \leq V_p(\xi) \leq c_p (|\xi|^2 + |\xi|^p)$ with $c_p:=\max\{1,2^{(p-4)/2}\}$.
    For the $2$-norm, by~\eqref{eq:DeGiorgi} and~$e\geq0$ we have $\int_0^T \lVert \partial_t \uu\rVert^2 \, \dd t \leq 2 E[\uu_0]$, which gives the estimate
    \begin{equation}\label{eq:2norm_basicupperbound}
      \lVert \uu(t)-\UU(t)\rVert 
      \leq 
      \lVert \uu_0-\UU(0)\rVert
      + \sqrt{2TE[\uu_0]} + T \lVert \partial_t \UU\rVert_{\infty}
      =:M_0 \quad \text{for all } t\in[0,T].
    \end{equation}
    To control the $p$-norm, we use the following basic interpolation inequality which is valid for any $p>2$:
    For every $\eps>0$ there exists a constant $C_\eps<\infty$ that only depends on $d$, $n$, $p$, and $\eps$ such that 
    \[
      \lVert \phi\rVert_p^p \leq \eps \lVert\nabla \phi\rVert_p^p + C_\eps \lVert \phi\rVert^p \quad \text{for all } \phi \in W^{1,p}(\torus;\R^n).
    \]
    We apply this with $\eps:= \gamma_K/(8 c_p \mathring{C})$. Then Jensen's inequality and~\eqref{eq:2norm_basicupperbound} give, for almost every $t\in(0,T)$,
    \begin{align*}
      c_p \mathring{C}\lVert \uu(t)-\UU(t) \rVert_p^p 
      &\leq \frac{\gamma_K}8 \int |\nabla \uu(t) -\nabla \UU(t)|^p\,\dd x 
      + c_p \mathring{C}C_\eps \lVert \uu(t)-\UU(t)\rVert^p
      \\&\leq
      \frac{\gamma_K}8 \int \big\langle \nu_{\cdot,t},V_p(\xi -\nabla \UU(t))\big\rangle\,\dd x 
      + c_p \mathring{C}C_\eps M_0^{p-2} \lVert \uu(t)-\UU(t) \rVert^2.
    \end{align*}
    Inserting into~\eqref{eq:coercivity} gives~\eqref{eq:coercivity_tilde} with $C_\ast = c_p \mathring{C}(1+C_\eps M_0^{p-2})+1$ in the case $p>2$.

    \step{Step 4: Gronwall argument.}
    Let $\alpha\in(0,\tfrac12)$. 
    Since $\uu,\UU \in \dot H^1((0,T);L^2)$ we have for almost every $T'\in(0,T)$
    \begin{align*}
      \lVert \uu(T')-\UU(T')\rVert^2
      &= \lVert \uu(0)-\UU(0)\rVert^2
      + 2\int_0^{T'} (\uu-\UU,\partial_t\uu-\partial_t\UU)\,\dd t
    \end{align*}
    and $2C_\ast(\uu-\UU,\partial_t\uu-\partial_t\UU) \leq \alpha \lVert \partial_t\uu-\partial_t\UU \rVert^2 +\tfrac{1}{\alpha} C_\ast^2 \lVert \uu-\UU \rVert^2 $ by H\"older's and Young's inequality.
    Plugging this into the relative entropy inequality~\eqref{eq:relative entropy inequality w error 2} gives
    \begin{align*}
      & \tilde \E(T') 
      +\Big(\frac12-\alpha\Big) \int_0^{T'} \! \lVert\partial_t \uu - \partial_t \UU\rVert^2\,\dd t 
      + \frac12 \int_0^{T'} \!\lVert\div \langle \nu_{\cdot,t}, DW\rangle - \div DW(\nabla \UU(t)) \rVert^2\,\dd t 
      \\
      &~~~~~\leq\tilde\E_0 + \int_0^{T'} \Big( M L_K \int \langle \nu, V_p(\xi-\nabla \UU) \rangle\,\dd x
      + \tfrac1\alpha C_\ast^2 \lVert \uu-\UU\rVert^2\Big) \, \dd t.
    \end{align*}
    By the coercivity~\eqref{eq:coercivity_tilde} and $\alpha\leq\frac12$, the last right-hand side term is bounded above by $\frac C\alpha \tilde \E(t)$ with constant $C:= \max\{ 4ML_K/\gamma_K, C_\ast^2\}$.
    Gronwall's inequality then yields the desired~\eqref{eq:relative entropy inequality}.
    \step{Step 5: weak--strong uniqueness.}
    If $\uu_0=\UU_0$, then $\tilde\E_0=0$, so the relative entropy inequality~\eqref{eq:relative entropy inequality} gives $\E(t)=0$, which by the coercivity~\eqref{eq:coercivity_tilde} gives $\uu=\UU$, $\nu_{x,t}=\delta_{\nabla \UU(x,t)}$ almost everywhere.
    This in turn implies $\E=\tilde\E=0$ and therefore $e=E[\UU]$ and $\delta e=0$ for almost all times.
    Finally, integrating the G{\aa}rding inequality~\eqref{eq:pf_ws!_garding} over $t$ and passing to the limit $k\to\infty$ as in Step~2 gives
    \[
      \limsup_{k\to \infty} \frac{\gamma_K}4 \int_0^T \int V_p (\nabla \vv_k -\nabla \UU) \, \dd x \,\dd t \leq \int_0^T \Big( \E(t) + \mathring{C} \int V_p(\uu-\UU)\,\dd x\Big) \,\dd t=0.
    \]
    Hence, $\nabla \vv_k \to \nabla \UU$ strongly in $L^p$ by Lemma~\ref{lemma:Vp}\,\ref{item:Vp_upgrade weak to strong}.
\end{proof}

\section*{AI Declaration}
The author used Anthropic's Claude (Opus 5.5 and Fable 5.2) in exploring and verifying proof arguments and to create parts of the manuscript. 
The author takes full responsibility for the content of the manuscript.

\section*{Acknowledgments}
The author is partly supported by the Deutsche Forschungsgemeinschaft (DFG, German Research
Foundation) under Germany's Excellence Strategy EXC 2181/1 - 390900948 (the Heidelberg
STRUCTURES Excellence Cluster). 
The author is grateful to L.\ Craig Evans for mentioning the problem and for plenty of insightful discussions while the author was a Morrey Visiting Assistant Professor at UC Berkeley.

\frenchspacing
\bibliographystyle{abbrv}
\bibliography{quasiconvex_gradientflows}

\end{document}